\documentclass[10pt]{amsart}
\usepackage{amsmath,amssymb}
\usepackage[margin=1.1in]{geometry}
\usepackage[dvipsnames]{xcolor}
\newtheorem{theorem}{Theorem}
\newtheorem{corollary}[theorem]{Corollary}
\newcommand{\Ric}{\operatorname{Ric}}
\newcommand{\tr}{\operatorname{tr}}
\newcommand{\R}{\mathbb R}
\newcommand{\A}{\mathcal A}
\newcommand{\by}{\bar\partial}

\title[The Ricci--Schur lemma does not generalize to conic Finsler metrics]{The Ricci--Schur lemma does not generalize to conic Finsler metrics}
\author{Sjors Heefer}
\address{Department of Mathematics and Computer Science, Eindhoven University of Technology, Eindhoven, The Netherlands}
\email{s.j.heefer@tue.nl}

\author{Fidel F. Villase\~nor}
\address{Department of Mathematics, University of Castilla-La Mancha, Ciudad Real, Spain}
\email{fidel.fernandez@uclm.es}

\author{Andrea Fuster}
\address{Department of Mathematics and Computer Science, Eindhoven University of Technology, Eindhoven, The Netherlands}
\email{a.fuster@tue.nl}

\begin{document}
\begin{abstract}
We show that the Ricci--Schur lemma fails for conic Finsler
metrics. More precisely, we construct Einstein metrics of
Randers type with nonconstant Einstein coefficient in every
dimension $n\geq3$ and every signature with at least one
positive direction. Such examples exist even on compact manifolds and, in positive-definite signature, can be geodesically complete. The construction is based on a
Ricci-flat pseudo-Riemannian metric $h$ and a positive
function $\phi$, and the Einstein coefficient is given
by $\tfrac12\Delta_h\phi$. In positive-definite signature,
the metrics satisfy $\|\beta\|_\alpha=1$ and are strongly
convex everywhere except along a single ray in each slit
tangent space. This establishes the sharpness of the bound
$\|\beta\|_\alpha<1$ in the Ricci--Schur lemma of Bao and
Robles.
\end{abstract}
\maketitle

\section{Introduction and main result}

On a connected pseudo-Riemannian manifold $(M,g)$ of dimension $n\geq3$, the Ricci--Schur lemma states that the Einstein condition
$\Ric^g=\lambda g$ forces $\lambda$ to be constant.
Whether the analogous statement holds in Finsler geometry
is a longstanding problem \cite{BR,SRR,CSZ,SY,V,HVF}.

Let $M$ be a smooth manifold.
A conic domain is an open subset $\A\subset TM\setminus\{0\}$
projecting onto $M$ and invariant under positive rescaling
in each fibre \cite{JS}. A conic pseudo-Finsler metric is a
smooth positive function $F$ on $\A$, positively homogeneous
of degree one in the fibre variable, whose fundamental tensor
\[
g_y(u,w)=\left.\frac12
\frac{\partial^2}{\partial s\,\partial t}
F^2(y+su+tw)\right|_{s=t=0},
\]
where $y\in\A\cap T_xM$ and $u,w\in T_xM$, is nondegenerate at every $y\in \A$.
We call the metric strongly convex if
its fundamental tensor is positive definite for every $y\in\A$, and regular
if $\A=TM\setminus\{0\}$.

The Einstein condition in Finsler geometry is
$\Ric^F=\lambda(x)F^2$, where $\Ric^F$ denotes the
two-homogeneous Ricci scalar, which in the pseudo-Riemannian
case $F^2=g(y,y)$ reduces to $\Ric^g(y,y)$.
The question is whether the Einstein condition forces
$\lambda$ to be constant when $n\geq3$.

The Ricci--Schur lemma is known to hold for regular Randers metrics \cite[Lemma~11]{BR}, for regular polynomial $(\alpha,\beta)$-metrics of
non-Randers type \cite{CST}, and for regular
weakly Landsberg metrics \cite{V}.  Kropina metrics provide a case in which
the lemma is known to hold even on arbitrary conic domains, both in
positive-definite signature \cite{ZS} and in arbitrary indefinite signature \cite{HVF}.

For a Randers metric $F=\alpha+\beta$, with $\alpha$ the norm of a Riemannian metric and $\beta$ a one-form, the bound
$\|\beta\|_\alpha<1$ ensures strong convexity and regularity. At $\|\beta\|_\alpha=1$, the fundamental tensor remains positive definite away from a single ray in
each slit tangent space \cite{JS,TY}. Tang and Yu studied
metrics at this threshold under the assumption of a constant Einstein coefficient \cite{TY}. This leaves open whether the Einstein condition alone forces the Einstein coefficient $\lambda$ to be constant.

We show that the Ricci--Schur lemma fails already for such Randers metrics. In every dimension $n\geq3$ and every signature
with at least one positive direction, we construct conic metrics of Randers type with nonconstant Einstein coefficient. To the best of our knowledge, these are the first counterexamples to the Ricci--Schur lemma in the conic pseudo-Finsler setting in dimension at least three. In positive-definite
signature, the examples satisfy $\|\beta\|_\alpha=1$ and omit
only a single ray in each slit tangent space, establishing the
sharpness of the Bao--Robles bound. The counterexamples can even be realized on compact manifolds and, in positive-definite signature, can be geodesically
complete (see Section~\ref{sec:compactness}). Moreover, within this construction, the Einstein coefficient can locally be prescribed as an arbitrary smooth function
of $n-1$ coordinates (see Section~\ref{sec:prescr}).

\begin{theorem}\label{thm:main}
Let $(N,h)$ be a pseudo-Riemannian manifold of dimension
$n-1$ with $n\geq3$, let $\phi\in C^\infty(N)$ be strictly
positive, and set $M=\R\times N$. Using the product splitting,
write $y\in T_{(t,x)}M$ as $y=y^t\partial_t+v$,
with $v\in T_xN$, and put
\begin{equation}\label{eq:F}
 F(y)=\frac{\sqrt{(y^t)^2+\phi h(v,v)}+y^t}{\phi}.
\end{equation}
On the nonempty open conic domain
\[
 \A=\{y\in TM:(y^t)^2+\phi h(v,v)>0,\ F(y)>0\},
\]
its fundamental tensor is nondegenerate and has the
same signature as $dt^2+h$. Its Ricci scalar satisfies
\begin{equation}\label{eq:ric}
 \Ric^F(y)=\Ric^h(v,v)+\frac12\Delta_h\phi\,F(y)^2,
\end{equation}
where $\Delta_h$ denotes the Laplace--Beltrami operator
of $h$, $\Delta_h\phi=\tr_h(\nabla^h d\phi)$. In particular, $F$ is Einstein on $\A$ if and
only if $h$ is Ricci-flat, in which case
$\lambda=\tfrac12\Delta_h\phi$.
\end{theorem}

\begin{corollary}\label{cor:all}
The Ricci--Schur lemma fails for conic pseudo-Finsler metrics in every dimension $n\geq3$ and every signature with at least one positive direction. In positive-definite signature, examples exist whose domains omit precisely one ray in each slit tangent space.
\end{corollary}

\begin{proof}
Take $h$ to be the standard pseudo-inner product on
$\R^{n-1}$ of arbitrary signature, with standard coordinates
$(x^1,\dots,x^{n-1})$. Set $N=\{x^1>0\}$ and
$\phi(x)=(x^1)^3$, and denote $h^{11}=\varepsilon\in\{1,-1\}$. By Theorem~\ref{thm:main},
\[
 F(y)=\frac{\sqrt{(y^t)^2+(x^1)^3h(v,v)}+y^t}{(x^1)^3},
 \qquad \Ric^F(y)=3\varepsilon x^1 F(y)^2.
\]
Thus the Einstein coefficient $\lambda(x)=3\varepsilon x^1$ is nonconstant. Varying the signature of $h$ gives every signature with at least one positive direction.

If $h$ is positive definite, the square root in \eqref{eq:F} is positive for every nonzero $y$, and $F(y)=0$ holds precisely on the negative $\partial_t$-ray. Thus $\A$ omits exactly that ray in the slit tangent space.
\end{proof}
The construction is of Randers type $F=\alpha+\beta$, with
\[
 \alpha^2(y)=\phi^{-2}(y^t)^2+\phi^{-1}h(v,v),
 \qquad \beta(y)=\phi^{-1}dt(y).
\]
The squared norm of the one-form $\beta$ with respect to the pseudo-Riemannian metric defining $\alpha^2$ is given by $\|\beta\|_\alpha^2=1$. Thus Corollary~\ref{cor:all} establishes the sharpness of the Bao--Robles bound in positive-definite signature: even at the threshold $\|\beta\|_\alpha=1$, the Einstein coefficient need not be constant.

\medskip
\noindent\textbf{Methodology.}
ChatGPT (OpenAI, GPT-6.2 and Astra) was used
in the generation of examples, the development of proof
strategies, and the preparation of the manuscript.
We take full responsibility for the correctness of all
statements and proofs presented in this article.

\section{Proof of Theorem~\ref{thm:main}}
In local coordinates $(x^i)$ on $N$, write $v=y^i\partial_i$,
and let $(x^\mu,y^\mu)=(t,x^i,y^t,y^i)$ denote the induced
coordinates on $TM$. We suppress the dependence on $y$ in the
notation for $F$ and the Ricci scalar.
Latin indices range over the transverse coordinates and Greek indices range over all coordinates (including $x^t=t$). We use the notation
\[
 r=\sqrt{(y^t)^2+\phi h_{ij}y^iy^j},\qquad
 y_i=h_{ij}y^j,\qquad \phi_i=\partial_i\phi,\qquad
 \phi^i=h^{ij}\phi_j,\qquad b=\phi_i y^i.
\]
Write $\partial_\mu=\partial/\partial x^\mu$ and $\by_\mu=\partial/\partial y^\mu$. Note that $F$ satisfies the implicit quadratic equation
\begin{equation}\label{eq:implicit}
 \phi F^2-2y^tF-h(v,v)=0
\end{equation}
and that
\begin{equation}\label{eq:r}
 r=\phi F-y^t>0.
\end{equation}
Differentiating \eqref{eq:implicit} with respect to $y^t$ and $y^i$, respectively, gives
\begin{equation}\label{eq:vertical}
 \by_t F=\frac Fr,\qquad \by_i F=\frac{y_i}{r}.
\end{equation}

\subsection{Fundamental tensor and signature}
The components of $g_y$ are $g_{\mu\nu}=\tfrac12\by_\mu\by_\nu F^2$.
Fix $y\in\A$, write $g=g_y$, and consider the vectors
\[
 V_i=\partial_i-\frac{y_i}{F}\partial_t.
\]
By \eqref{eq:vertical}, $V_i^\mu\by_\mu F=0$. Differentiating \eqref{eq:implicit} twice with respect to the fibre coordinates and contracting with $V_i,V_j$, all terms containing a first derivative of $F$ vanish because $V_i^\mu\by_\mu F=0$. The remaining terms give
\[
 r\,V_i^\mu V_j^\nu\by_\mu\by_\nu F=h_{ij},
 \quad \implies \quad g(V_i,V_j)=V_i^\mu V_j^\nu F \by_\mu\by_\nu F = \frac Fr h_{ij}.
\]
By homogeneity, $g(y,y)=F^2$ and $g(y,V_i)=F V_i^\mu\by_\mu F=0$. Since $y^\mu\by_\mu F=F>0$ and the $V_i$ are linearly independent, $(y,V_1,\ldots,V_{n-1})$ is a basis for the tangent space. In this basis the matrix of the fundamental tensor is
\[
\begin{pmatrix}F^2&0\\0&\dfrac Fr h_{ij}\end{pmatrix}.
\]
As $F,r>0$, this proves the claimed nondegeneracy and signature.

\subsection{Geodesic spray}
Following \cite[Eq.~(1.15)]{H}, we use the convention $\ddot x^\mu+G^\mu=0$. Along an affinely parametrized geodesic, $F$ is constant. Since $F$ is independent of the coordinate $t$, the Euler--Lagrange equations also conserve $\by_t F^2=2F^2/r$, and hence $r$ is constant.

Differentiating \eqref{eq:implicit} with respect to $x^i$ yields
\begin{equation}\label{eq:baseF}
 2r\partial_i F=\partial_i h_{jk}y^jy^k-F^2\phi_i.
\end{equation}
Using $\by_i F^2=2F\by_i F$ and $\partial_i F^2=2F\partial_i F$ in \eqref{eq:vertical} and \eqref{eq:baseF} gives
\[
 \by_i F^2=\frac{2F}{r}h_{ij}y^j,\qquad
 \partial_i F^2=\frac Fr\bigl(\partial_i h_{jk}y^jy^k-F^2\phi_i\bigr).
\]
Since $F/r$ is constant along geodesics, the transverse Euler--Lagrange equations reduce to
\[
 2\frac{d}{d\tau}(h_{ij}y^j)-\partial_i h_{jk}y^jy^k=-F^2\phi_i,
\]
where $\tau$ is the affine parameter. Equivalently, if $\Gamma^i_{jk}$ are the Christoffel symbols of $h$, then
\[
 \ddot x^i+\Gamma^i_{jk}y^jy^k=-\frac12F^2\phi^i.
\]
Rearranging \eqref{eq:r} as $y^t=\phi F-r$ and differentiating along the geodesic, where $F$ and $r$ are constant, gives $\ddot t=F\phi_i y^i=Fb$. The spray coefficients are therefore
\begin{equation}\label{eq:spray}
 G^t=-Fb,\qquad G^i=\Gamma^i_{jk}y^jy^k+\frac12F^2\phi^i.
\end{equation}
Write $G^\mu=G_0^\mu+\Delta G^\mu$, where $G_0$ is the Levi-Civita spray of $dt^2+h$. Then
\begin{equation}\label{eq:deltaG}
 \Delta G^t=-Fb,\qquad \Delta G^i=\frac12F^2\phi^i.
\end{equation}

\subsection{Vertical derivatives}
Put $A^\mu{}_{\nu}=\tfrac12\by_\nu \Delta G^\mu$, the difference of the nonlinear connection coefficients. Differentiating \eqref{eq:deltaG} vertically and using \eqref{eq:vertical}, we obtain
\[
 \begin{aligned}
 A^t{}_t&=-\frac{Fb}{2r},&
 A^t{}_j&=-\frac{by_j}{2r}-\frac F2\phi_j,\\
 A^i{}_t&=\frac{F^2}{2r}\phi^i,&
 A^i{}_j&=\frac{F}{2r}\phi^iy_j.
 \end{aligned}
\]
Since $\phi^iy_i=b$, a straightforward calculation shows that 
\begin{align}
 \tr A &=0; \label{eq:trace} \\
 \tr(A^2) &=-\frac{F^3}{2r}\phi_i\phi^i.\label{eq:trace2}
\end{align}
\subsection{Base derivatives}
At an arbitrary base point, choose normal coordinates for $h$, so that $\partial_k h_{ij}=0$ and $\Gamma^i_{jk}=0$ there. Then \eqref{eq:baseF} reduces to
\[
 \partial_i F=-\frac{F^2}{2r}\phi_i.
\]
Since $\Delta G^\mu$ is independent of $t$, equation \eqref{eq:deltaG} yields
\begin{align}
 \partial_\mu \Delta G^\mu
 &=\frac12\partial_i(F^2\phi^i)
 =F\phi^i\partial_i F+\frac12F^2\partial_i\phi^i\notag\\
 &=-\frac{F^3}{2r}\phi_i\phi^i+\frac12F^2\Delta_h\phi.\label{eq:div}
\end{align}

\subsection{Ricci curvature}
Following \cite[Eqs.~(2.14), (2.32), (2.34)]{H}, the nonlinear connection coefficients are $N^\mu{}_{\nu}=\tfrac12\by_\nu G^\mu$. The Ricci scalar is $\Ric^F=y^\nu(\delta_\mu N^\mu{}_{\nu}-\delta_\nu N^\mu{}_{\mu})$, where $\delta_\mu=\partial_\mu-N^\rho{}_{\mu}\by_\rho$. By homogeneity and symmetry of the vertical derivatives of the spray, this becomes
\begin{equation}\label{eq:ricformula}
 \Ric^F=\partial_\mu G^\mu-y^\nu\partial_\nu N^\mu{}_{\mu}
 +G^\nu\by_\nu N^\mu{}_{\mu}-N^\mu{}_{\nu}N^\nu{}_{\mu}.
\end{equation}
Let $\Ric_0$ denote the Ricci scalar associated with
the background spray $G_0$. In the chosen normal coordinates, $G_0$ and its vertical derivatives vanish at the base point. Hence, using \eqref{eq:trace}, \eqref{eq:trace2} and \eqref{eq:div} and noting that $N^\mu{}_\nu = \tfrac{1}{2}\bar\partial_\nu G_0^\mu + A^\mu{}_\nu = A^\mu{}_\nu$, we find that
\begin{align*}
 \Ric^F&=\Ric_0 + \partial_\mu \Delta G^\mu - y^\nu\partial_\nu \tr(A)+\Delta G^\nu\bar\partial_\nu\tr(A)-\tr(A^2)\\
 &=\Ric_0+\frac12F^2\Delta_h\phi.
\end{align*}
Since $G_0$ is the Levi-Civita spray of $dt^2+h$, we have $\Ric_0=\Ric^h(v,v)$. This proves \eqref{eq:ric} at the arbitrarily chosen point and hence on all of $\A$.

\subsection{Einstein condition}
If $h$ is Ricci-flat, the Einstein condition follows immediately from \eqref{eq:ric}. Conversely, suppose $\Ric^F=\lambda F^2$. Taking $v=0$ and $y^t>0$ in \eqref{eq:ric} gives $\lambda=\tfrac12\Delta_h\phi$. Consequently $\Ric^h(v,v)=0$ for every $y\in\A$. Differentiating twice with respect to the fibre coordinates yields $\Ric^h=0$, completing the proof of Theorem~\ref{thm:main}. \qed

\section{Compactness and geodesic completeness}\label{sec:compactness}
The counterexamples can also be realized on compact manifolds.
Indeed, the construction
descends to the torus $M=S^1\times\mathbb T^{n-1}$, with $h$
induced by a standard pseudo-inner product on $\mathbb R^{n-1}$
and coordinates taken modulo $2\pi$. Choosing
$\phi=2+\cos x^1$ yields the nonconstant Einstein coefficient
$\lambda=-\tfrac12\varepsilon\cos x^1$, with
$\varepsilon=h^{11}\in\{1,-1\}$.

In positive-definite signature, these examples are moreover
geodesically complete. Indeed, both $F$ and $r$ are constant and positive 
along affinely parametrized geodesics. Since $r$ is the norm
of the Riemannian metric $dt^2+\phi h$ and $M$ is compact,
the common level sets of $F$ and $r$ for strictly positive
values are compact subsets of $\A$. Geodesic completeness
then follows from standard ODE theory.

\section{Prescribing the Einstein coefficient}\label{sec:prescr}
The construction reduces the Einstein condition to $\Delta_h\phi=2\lambda$. If $h$ is flat and the transverse coordinates $(x^1,\dots,x^{n-1})$ are pseudo-orthonormal, then for a function $\phi(x^1)$ of one transverse coordinate, this reduces to $\phi''(x^1)=2\varepsilon\lambda(x^1)$, where $\varepsilon = h_{11}=\pm 1$. Hence every smooth function $\lambda(x^1)$ is realized locally by solving the corresponding ODE for $\phi$ and adding a constant to make $\phi$ positive. 

More generally, for any Ricci-flat pseudo-Riemannian metric $h$, one may locally prescribe an arbitrary smooth function $\lambda$ on $N$. Indeed, since the principal symbol $p(x,\xi)=-h^{ij}(x)\xi_i\xi_j$ of $\Delta_h$ satisfies $\partial_\xi p\neq 0$ for all $\xi\neq 0$,
local smooth solvability of $\Delta_h\phi=2\lambda$
follows from \cite[Remark~1, p.~65]{Hormander}. Adding a constant to $\phi$ ensures its positivity
on a sufficiently small neighbourhood.

\end{document}